\documentclass[11pt,reqno]{amsart}
\usepackage[T1]{fontenc}
\usepackage[utf8]{inputenc}
\usepackage{lmodern}
\usepackage{amsmath,amssymb,amsthm}
\usepackage[left=1in,right=1in,top=0.9in,bottom=0.9in]{geometry}
\usepackage{enumitem}
\usepackage{microtype}
\usepackage{xurl}
\usepackage[colorlinks=true,linkcolor=blue,citecolor=blue,urlcolor=blue,
  pdftitle={The Randic index and the radius of a graph},
  pdfauthor={Aleksandar Ilic}]{hyperref}

\newtheorem{theorem}{Theorem}[section]
\newtheorem{lemma}[theorem]{Lemma}
\newtheorem{proposition}[theorem]{Proposition}
\numberwithin{equation}{section}

\newcommand{\rad}{\operatorname{rad}}
\newcommand{\diam}{\operatorname{diam}}
\newcommand{\ecc}{\operatorname{ecc}}

\title{The Randi\'c index and the radius of a graph}

\author{Aleksandar Ilic}
\address{Meta, Menlo Park, California, USA}
\email{aleksandari@gmail.com}


\date{}

\begin{document}

\begin{abstract}
For a finite simple graph $G$, the Randi\'c index is $R(G)=\sum_{uv\in E(G)}(d_ud_v)^{-1/2}$, where $d_v$ is the degree of $v$. We prove that $R(G)\ge\rad(G)$ for every connected $G$ except even-order paths on at least four vertices. In particular, this implies Fajtlowicz's conjecture $R(G)\ge\rad(G)-1$ for all connected graphs. A minimal counterexample must have a single two-connected core with at most one pendant path attached at each core vertex. Estimates for deleting the pendant tips and for deleting individual core edges give incompatible bounds on the size of the core. The only external graph-index theorem used is the diameter bound of Dvo\v r\'ak, Lidick\'y, and \v Skrekovski for the modified Randi\'c index.
\end{abstract}

\maketitle

\section{Introduction}\label{sec:intro}

All graphs considered in this paper are finite and simple. For a graph $G$ and a vertex $v\in V(G)$, let $d_v$ be the degree of $v$ in $G$. The \emph{Randi\'c index} (or connectivity index) \cite{Ran75} and its modified version \cite{DLS11} are defined by
\[
 R(G)=\sum_{uv\in E(G)}\frac{1}{\sqrt{d_ud_v}},\qquad
 Q(G)=\sum_{uv\in E(G)}\frac{1}{\max\{d_u,d_v\}},
\]
with isolated vertices contributing nothing to either sum. Clearly $R(G)\ge Q(G)$ edgewise. For a connected graph $G$, write $d(u,v)$ for the shortest-path distance between $u$ and $v$. The \emph{eccentricity} of $v$ is $\ecc(v)=\max_{u\in V(G)}d(v,u)$, the \emph{radius} is $\rad(G)=\min_{v\in V(G)}\ecc(v)$, the \emph{diameter} is $\diam(G)=\max_{v\in V(G)}\ecc(v)$, and a \emph{center} is a vertex of eccentricity $\rad(G)$.

In 1988, Fajtlowicz \cite{Faj88} conjectured from the Graffiti program that $R(G)\ge\rad(G)-1$ for every connected graph $G$. Using AutoGraphiX, Caporossi and Hansen \cite{CH00} investigated extremal relations between $R(G)$ and distance invariants, leading to the strengthened conjecture that $R(G)\ge\rad(G)$ for every connected graph other than an even-order path on at least four vertices (see \cite{CPS12,DTZ15}). The exception is genuine: for $s\ge2$, the path $P_{2s}$ has $\rad(P_{2s})=s$ and
\[
 R(P_{2s})=s-\frac{3}{2}+\sqrt{2}<s,
\]
though it still satisfies $R(P_{2s})>\rad(P_{2s})-1$.

Partial results toward these conjectures have been established for graphs of small cyclomatic number and several restricted graph classes \cite{DTZ15,LG09,YL09}, for graphs of maximum degree at most four \cite{CPS12}, and for cactus graphs \cite{Doi23}. Here we prove the full strengthened inequality.

\begin{theorem}\label{thm:main}
Every finite connected simple graph $G$ other than an even-order path $P_{2s}$ with $s\ge2$ satisfies
\[
 R(G)\ge \rad(G).
\]
Equality holds for $K_1$, $P_2$, and every even cycle $C_{2k}$ ($k\ge2$). In particular, $R(G)\ge \rad(G)-1$ holds for every finite connected simple graph $G$.
\end{theorem}

The only external theorem about a graph index used without proof is the following diameter bound of Dvo\v r\'ak, Lidick\'y, and \v Skrekovski \cite{DLS11} (where $Q$ is denoted $R_0$), which immediately implies $R(G)\ge \diam(G)/2\ge\rad(G)/2$.

\begin{theorem}[Dvo\v r\'ak--Lidick\'y--\v Skrekovski {\cite[Theorem~3]{DLS11}}]\label{thm:dls}
Every connected graph $H$ satisfies $Q(H)\ge \diam(H)/2$.
\end{theorem}

\noindent\textbf{Overview of the proof.}
Suppose Theorem~\ref{thm:main} fails, and choose a counterexample $G$ minimizing $(|V(G)|,|E(G)|)$ lexicographically. After collecting elementary order and deletion bounds in Section~\ref{sec:prelim}, we prove in Section~\ref{sec:structure} that every nontrivial block of $G$ contains at least three cut or radius-essential vertices, which forces $G$ to consist of a single two-connected core $Z$ containing all centers together with at most one private pendant path per vertex of $Z$. In Section~\ref{sec:budgets} we show that every vertex of $Z$ has degree at least $3$ and every noncut, nonessential vertex of $Z$ has degree at least $7$; we then obtain two budgets, one from deleting all pendant tips and one from summing single-edge changes in $Z$. Finally, in Section~\ref{sec:counting}, assigning each essential vertex a witnessing center injectively and isolating mutual witness pairs yields upper bounds on $|V(Z)|$ and on the neighborhood of a maximum-degree vertex that contradict the distances forced by $\rad(G)\ge4$.

Theorem~\ref{thm:dls} is invoked once, in Lemma~\ref{lem:pairs}, to rule out a disconnecting pair of mutual witness centers. Neither the maximum-degree-four theorem \cite{CPS12} nor a separate proof for trees is needed.

\section{Preliminaries and deletion calculus}\label{sec:prelim}

Throughout, let $n=|V(G)|$, $m=|E(G)|$, $r=\rad(G)$, and $D=\Delta(G)$ (the maximum degree). All weights below are defined with respect to the degrees of the \emph{original} graph $G$. For $v\in V(G)$ with $d_v\ge1$, write
\[
 h_v=d_v^{-1/2},\qquad S_v=\sum_{w\sim v}h_w,\qquad t_v=h_vS_v.
\]
For an integer $d\ge2$, define
\begin{gather*}
 f(d)=(d-1)^{-1/2}-d^{-1/2},\qquad
 a(d)=\frac{f(d)}{d^{-1/2}}=\sqrt{\frac{d}{d-1}}-1,\\
 \lambda(d)=(d-1)a(d)=\frac{1}{1+\sqrt{d/(d-1)}}<\frac{1}{2},
\end{gather*}
and abbreviate $f_v=f(d_v)$, $a_v=a(d_v)$, and $\lambda_v=\lambda(d_v)$ when $d_v\ge2$. Note that $a(d)$ decreases and $\lambda(d)$ increases with $d$. For $w\sim v$ with $d_w\ge2$, put $m_w(v)=(S_w-h_v)/(d_w-1)\le 1$. Write
\[
 X_v=R(G)-R(G-v),\qquad A_{xy}=R(G-xy)-R(G).
\]

\begin{lemma}[Order bounds]\label{lem:order}
\leavevmode
\begin{enumerate}[label=\textup{(\alph*)},leftmargin=2.2em,itemsep=2pt]
\item \textup{(Bollob\'as--Erd\H os \cite{BE98})} If $G$ has $m\ge1$ edges and no isolated vertices, then $R(G)\ge\sqrt{n-1}$.
\item If $G$ is connected with maximum degree $D\ge2$, then $n\ge 2r+D-2$.
\end{enumerate}
\end{lemma}

\begin{proof}
(a) Put $q=2m-n+1\ge1$. For each $v\in V(G)$, the vertex $v$ contributes $d_v$ and each of its $n-1-d_v$ nonneighbors contributes at least $1$ to $\sum_{x\in V(G)}d_x=2m$, so $\sum_{u\sim v}d_u\le q$. Hence
\[
 \sum_{uv\in E(G)}d_ud_v=\frac{1}{2}\sum_{v\in V(G)}d_v\sum_{u\sim v}d_u\le mq.
\]
Writing $T=\sum_{uv\in E(G)}\sqrt{d_ud_v}$, two applications of Cauchy--Schwarz give $T\le m\sqrt{q}$ and $m^2\le R(G)T$. Therefore $R(G)\ge m/\sqrt{q}\ge\sqrt{n-1}$, since $m^2-(n-1)q=(m-n+1)^2\ge0$. (Connectedness is not used.)

(b) Extend the star at a maximum-degree vertex $v$ to a spanning tree $T$ of $G$. Each of the $D$ components of $T-v$ contains a leaf of $T$, so $T$ has at least $D$ leaves. A longest path in $T$ contains at most two leaves of $T$, whence $\diam(T)\le n-D+1$. Since $r\le \rad(T)=\lceil\diam(T)/2\rceil$, we have $2r-1\le \diam(T)\le n-D+1$, giving $n\ge 2r+D-2$.
\end{proof}

\begin{lemma}[Deletion calculus]\label{lem:calc}
\leavevmode
\begin{enumerate}[label=\textup{(\alph*)},leftmargin=2.2em,itemsep=2pt]
\item For every edge $xy\in E(G)$ with $d_x,d_y\ge2$,
\begin{equation}\label{eq:edge}
 A_{xy}=-h_xh_y+f_x(S_x-h_y)+f_y(S_y-h_x).
\end{equation}
\item Let $v\in V(G)$ have $d_v\ge1$ and all neighbors of degree at least $2$, and set
\[
 U_v=\sum_{w\sim v}f_w(S_w-h_v)=\sum_{w\sim v}h_w\lambda_wm_w(v),\qquad
 I_v=\sum_{xy\in E(G[N(v)])}f_xf_y.
\]
Then $X_v=t_v-U_v-I_v$, and
\begin{equation}\label{eq:coarse}
 X_v\ge \sum_{w\sim v}h_w\bigl(h_v-\tfrac{1}{2}m_w(v)\bigr).
\end{equation}
\item Whenever $d_x,d_y\ge3$, we have
\begin{equation}\label{eq:quad}
 f_xf_y\le \tfrac{1}{8}(f_xh_y+f_yh_x).
\end{equation}
In particular, if $d_v\ge1$ and every neighbor of $v$ has degree at least $3$, then $I_v\le U_v/8$.
\item If $d_v\ge2$, every neighbor of $v$ has degree at least $2$, and $\sigma_v:=\sum_{e\ni v}A_e$, then $U_v=\sigma_v+(1-\lambda_v)t_v$. If in addition every neighbor of $v$ has degree at least $3$, then
\begin{equation}\label{eq:star}
 X_v\ge \frac{9}{8}\Bigl(\bigl(\lambda_v-\tfrac{1}{9}\bigr)t_v-\sigma_v\Bigr).
\end{equation}
\end{enumerate}
\end{lemma}

\begin{proof}
(a) Deleting $xy$ removes weight $h_xh_y$; only $x$ and $y$ change degree, raising each other edge at $x$ by $f_xh_u$ and each other edge at $y$ by $f_yh_u$.

(b) Deleting $v$ removes edges of total weight $t_v$ and changes the weight of each $w\in N(v)$ from $h_w$ to $h_w+f_w$. A surviving edge with one end $w\in N(v)$ increases by $f_wh_y$, while an edge $xy$ with both ends in $N(v)$ increases by $f_xh_y+f_yh_x+f_xf_y$. Collecting the linear gains gives $U_v$, and the products $f_xf_y$ give $I_v$, proving $X_v=t_v-U_v-I_v$. Next, $(1+a_w)^2=d_w/(d_w-1)$ gives $\frac{1}{2}a_w^2=\frac{1}{2(d_w-1)}-a_w=(\frac{1}{2}-\lambda_w)/(d_w-1)$. On each edge $xy\in E(G[N(v)])$,
\[
 f_xf_y=h_xh_ya_xa_y\le \frac{1}{2}h_xh_y(a_x^2+a_y^2).
\]
Summing over $xy\in E(G[N(v)])$ gives $I_v\le \sum_{w\sim v}h_w(\frac{1}{2}-\lambda_w)m_w(v)$, since every neighbor of $w$ in $N(v)$ contributes to $S_w-h_v=(d_w-1)m_w(v)$ and the remaining terms are nonnegative. Combining with $X_v=t_v-U_v-I_v$ yields \eqref{eq:coarse}.

(c) For $d\ge3$, $a(d)\le a(3)=\sqrt{3/2}-1<\frac{1}{4}$ (as $3/2<25/16$). Thus $a_xa_y=(a_xa_y+a_ya_x)/2\le(a_x+a_y)/8$; multiplying by $h_xh_y$ gives \eqref{eq:quad}. Summing \eqref{eq:quad} over $E(G[N(v)])$ gives $I_v\le U_v/8$.

(d) Summing \eqref{eq:edge} over all $w\sim v$ gives $\sigma_v=-h_vS_v+f_v(d_v-1)S_v+U_v=-(1-\lambda_v)t_v+U_v$. When every neighbor of $v$ has degree at least $3$, parts (b) and (c) yield $X_v\ge t_v-\frac{9}{8}U_v=\frac{9}{8}\bigl((\lambda_v-\frac{1}{9})t_v-\sigma_v\bigr)$.
\end{proof}

In a connected graph $G$ with $n\ge2$ and radius $r$, call a noncut vertex $v$ \emph{essential} if $\rad(G-v)<r$, and \emph{free} if $\rad(G-v)\ge r$. Cut vertices are neither essential nor free.

\begin{lemma}[Essential vertices]\label{lem:essential}
Let $G$ be connected with $n\ge2$ and radius $r$, and let $v\in V(G)$. Then $v$ is essential if and only if some center $c$ of $G$ has $v$ as its unique farthest vertex; moreover, every essential vertex satisfies $\rad(G-v)=r-1$.
\end{lemma}

\begin{proof}
Suppose first that $v$ is noncut and $G-v$ has a center $c$ of eccentricity $s<r$ in $G-v$. Since distances do not increase upon reinserting $v$, every $y\ne v$ satisfies $d(c,y)\le s$, and picking a neighbor of $v$ gives $d(c,v)\le s+1$. As $\ecc_G(c)\ge r>s$, we must have $s=r-1$, $d(c,v)=r$, and $d(c,y)\le r-1$ for all $y\ne v$. Thus $c$ is a center of $G$ whose unique farthest vertex is $v$, and $\rad(G-v)=r-1$.

Conversely, suppose a center $c$ of $G$ has $v$ as its unique farthest vertex (at distance $r$). For any $y\ne v$, every shortest $c$--$y$ path in $G$ has length at most $r-1$ and therefore avoids $v$. Hence $G-v$ is connected and $\ecc_{G-v}(c)\le r-1$, so $v$ is essential.
\end{proof}

Whenever a center $c$ has $v$ as its unique farthest vertex, we call $c$ a \emph{witness} of $v$.

\section{Minimal counterexample and central block}\label{sec:structure}

Assume for contradiction that Theorem~\ref{thm:main} fails, and fix a counterexample $G$ minimizing $(n,m)$ lexicographically. Thus $G$ is connected, not an even path $P_{2s}$ ($s\ge2$), and $R(G)<r$.

\begin{lemma}[Minimal counterexample properties]\label{lem:min}
\leavevmode
\begin{enumerate}[label=\textup{(\alph*)},leftmargin=2.2em,itemsep=2pt]
\item $D\ge3$, $n\ge4$, $r\ge2$, and $n\ge 2r+1$.
\item Every nonbridge edge $e\in E(G)$ satisfies $A_e>0$.
\item Every free vertex $v$ satisfies $X_v<0$ and $d_v\ge5$.
\item Every leaf of $G$ is essential.
\end{enumerate}
\end{lemma}

\begin{proof}
(a) If $D\le1$, then $G\in\{K_1,P_2\}$ and $R(G)=\rad(G)$. If $D=2$, then $G$ is a path $P_n$ ($n\ge3$) or a cycle $C_n$ ($n\ge3$). For $n\ge3$, $R(P_n)=\sqrt{2}+(n-3)/2$, which exceeds $\rad(P_n)=(n-1)/2$ when $n$ is odd (while even $n\ge4$ is excluded), and $R(C_n)=n/2\ge\lfloor n/2\rfloor=\rad(C_n)$, with equality for even $n$. Thus $D\ge3$, hence $n\ge D+1\ge4$. Lemma~\ref{lem:order}(a) gives $r>R(G)\ge\sqrt{n-1}\ge\sqrt{3}>1$, so $r\ge2$, and Lemma~\ref{lem:order}(b) gives $n\ge 2r+D-2\ge 2r+1$.

(b) Deleting a nonbridge edge $e$ leaves a connected graph $G-e$ on $n$ vertices with $m-1$ edges and $\rad(G-e)\ge r$. If $G-e$ is an excluded even path $P_{2s}$, then $2s=n\ge 2r+1$ forces $2s\ge 2r+2$, so $s\ge r+1$ and $R(G-e)=s-\frac{3}{2}+\sqrt{2}>s-1\ge r>R(G)$. Otherwise minimality gives $R(G-e)\ge\rad(G-e)\ge r>R(G)$. Hence $A_e>0$.

(c) Let $v$ be free, so $G-v$ is connected on $n-1$ vertices with $\rad(G-v)\ge r$. If $G-v$ is not an excluded path, minimality gives $R(G-v)\ge r>R(G)$, i.e.\ $X_v<0$. If $G-v=P_{2s}$ with $s\ge r+1$, then again $R(P_{2s})>s-1\ge r>R(G)$. The remaining case is $G-v=P_{2r}$ ($r\ge2$). Then $n=2r+1$, so $n\ge 2r+D-2$ forces $D\le3$. Put $k=d_v\in\{1,2,3\}$. Because $G-v=P_{2r}$ is connected on $2r\ge4$ vertices, every neighbor $w$ of $v$ has $2\le d_w\le D\le3$, so $h_w\ge 3^{-1/2}$. Moreover, since $k\le3<4$, we have $h_v-\frac{1}{2}m_w(v)\ge k^{-1/2}-\frac{1}{2}>0$. Lemma~\ref{lem:calc}(b) therefore gives
\[
 X_v\ge \frac{\sqrt{k}-k/2}{\sqrt{3}}\ge 1-\frac{\sqrt{3}}{2}>\frac{1}{10}>\frac{3}{2}-\sqrt{2},
\]
where the second inequality holds by concavity of $\sqrt{k}-k/2$ on $[1,3]$ together with $(2\sqrt{3})^{-1}>1-\sqrt{3}/2$ (as $\sqrt{3}<2$), the third holds by $\sqrt{3}<9/5$ ($75<81$), and the fourth by $\sqrt{2}>7/5$ ($50>49$). Hence $R(G)=R(P_{2r})+X_v>r$, a contradiction. Thus $X_v<0$ for every free vertex $v$.

(d) Let $v$ be a leaf. Since $n\ge4$, $v$ is noncut and its unique neighbor $u$ has degree $d\ge2$. Deleting $v$ removes weight $h_u$ and increases each of the other $d-1$ edges at $u$ by $f_uh_w\le f_u$, so $X_v\ge h_u-(d-1)f_u=\sqrt{d}-\sqrt{d-1}>0$. By (c), $v$ cannot be free, so $v$ is essential.

To complete (c), let $v$ be free. By (d), $d_v\ge2$, and $v$ cannot be adjacent to a leaf (deleting $v$ would separate that leaf from the remaining $n-2\ge2$ vertices, contradicting that $v$ is noncut). If $2\le d_v\le4$, then $h_v\ge\frac{1}{2}\ge\frac{1}{2}m_w(v)$ for every $w\sim v$, so \eqref{eq:coarse} yields $X_v\ge0$, contradicting $X_v<0$. Thus $d_v\ge5$.
\end{proof}

A \emph{block} of $G$ is a maximal connected subgraph without a cut vertex; bridges count as blocks of order $2$, and blocks of order at least $3$ are two-connected.

\begin{lemma}[Block lemma]\label{lem:block}
Every block $B$ of $G$ with $|V(B)|\ge3$ contains at least three vertices that are cut vertices or essential.
\end{lemma}

\begin{proof}
Suppose otherwise, and let $L\subseteq V(B)$ with $|L|\le2$ contain every cut or essential vertex of $G$ lying in $B$. Put $A=V(B)\setminus L$ and $k=|A|$. Every $u\in A$ is free and noncut, so $u$ belongs only to the block $B$; thus $N(u)\subseteq V(B)$ and $d_u\ge5$ by Lemma~\ref{lem:min}(c). Since $|L|\le2$, each $u\in A$ has $d_{G[A]}(u)\ge d_u-2\ge3$, whence $k\ge4$, $G[A]$ has no isolated vertices, and $d_u\le\frac{5}{3}d_{G[A]}(u)$. By Lemma~\ref{lem:order}(a),
\begin{equation}\label{eq:mass}
 M_A:=\sum_{uv\in E(G[A])}h_uh_v\ge \frac{3}{5}R(G[A])\ge \frac{3}{5}\sqrt{k-1}.
\end{equation}

Every vertex in $N(A):=\bigcup_{u\in A}N(u)\subseteq V(B)$ has degree at least $2$ in $G$. For $w\in V(G)$, set $\eta_w=|N(w)\cap A|$, $e_w=d_w-\eta_w$, $S_A(w)=\sum_{x\in N(w)\cap A}h_x$, and $S_{A^c}(w)=S_w-S_A(w)$. Summing \eqref{eq:coarse} over $u\in A$ and grouping by $w\in N(A)$, the positive sum is $\sum_wh_wS_A(w)$ and the subtracted sum is
\[
 \frac{1}{2}\sum_{w\in N(A)}\frac{h_w}{d_w-1}\sum_{u\in N(w)\cap A}(S_w-h_u)
 =\frac{1}{2}\sum_{w\in N(A)}\frac{h_w}{d_w-1}\bigl((\eta_w-1)S_A(w)+\eta_wS_{A^c}(w)\bigr).
\]
Since $2-(\eta_w-1)/(d_w-1)=1+e_w/(d_w-1)$, we obtain
\[
 \sum_{u\in A}X_u\ge \frac{1}{2}\sum_{w\in N(A)}h_w\left[\left(1+\frac{e_w}{d_w-1}\right)S_A(w)-\frac{\eta_w}{d_w-1}S_{A^c}(w)\right].
\]
Because $d_{G[A]}(u)\ge3$ for every $u\in A$, we have $A\subseteq N(A)$, so the positive terms with $w\in A$ give at least $\frac{1}{2}\sum_{w\in A}h_wS_A(w)=M_A$. Let $\partial_A$ be the sum of $h_uh_w$ over edges joining $A$ to $A^c$. Whenever a negative interior term ($w\in A$) is nonzero, $e_w\ge1$, so $\eta_w/(d_w-1)\le1$; thus the negative interior terms subtract at most $\partial_A/2$. The positive exterior terms ($w\in N(A)\setminus A$) contribute at least $\partial_A/2$. Cancelling them leaves
\[
 \sum_{u\in A}X_u\ge M_A-\frac{1}{2}\sum_{w\in N(A)\setminus A}\frac{h_w\eta_wS_{A^c}(w)}{d_w-1}.
\]

Since $N(A)\setminus A\subseteq L$, there are at most two exterior summands. For each $w\in N(A)\setminus A$, write $\eta=\eta_w\in\{1,\dots,k\}$ and $e=e_w$. If $e=0$ the summand is $0$; otherwise $S_{A^c}(w)\le e$, so the summand is at most $\eta e/[(\eta+e-1)\sqrt{\eta+e}]$. When $\eta=1$, this is $e/(e\sqrt{e+1})\le 1/\sqrt{2}$. When $\eta\ge2$, it is bounded by
\[
 \frac{\eta e}{(\eta-1+e)^{3/2}}\le \frac{2\eta}{3\sqrt{3}\sqrt{\eta-1}},
\]
where the inequality is AM--GM on $\eta-1,e/2,e/2$. The right-hand side increases for integer $\eta\ge2$ (consecutive squares compare by $\frac{(\eta+1)^2}{\eta}-\frac{\eta^2}{\eta-1}=\frac{\eta^2-\eta-1}{\eta(\eta-1)}>0$) and exceeds $1/\sqrt{2}$ already at $\eta=2$ ($32>27$). With at most two summands and the factor $\frac{1}{2}$, the subtracted total is at most
\[
 \frac{2k}{3\sqrt{3}\sqrt{k-1}}\le \frac{8}{9\sqrt{3}}\sqrt{k-1}<\frac{3}{5}\sqrt{k-1},
\]
using $k/(k-1)\le 4/3$ for $k\ge4$ and $8^2\cdot 5^2=1600<2187=9^2\cdot 3^3$. By \eqref{eq:mass}, $\sum_{u\in A}X_u>0$, contradicting $X_u<0$ for every free $u\in A$.
\end{proof}

\begin{proposition}[Core-and-paths structure]\label{prop:structure}
The graph $G$ consists of a two-connected block $Z$ of order at least $3$ containing every center of $G$, together with pairwise disjoint pendant paths $p\,x_p\cdots y_p$ of lengths $\ell_p\ge1$, one attached at each root $p$ in a subset $P\subseteq V(Z)$ and meeting $Z$ only at $p$. Every tip $y_p$ is essential, and $V(Z)$ partitions into
\[
 V(Z)=P\sqcup C\sqcup F,
\]
where $C$ and $F$ are the sets of essential and free nonroots of $Z$, respectively.
\end{proposition}

\begin{proof}
We first recall the Harary--Norman observation \cite{HN53} that no cut vertex $z$ separates two centers of $G$: otherwise, for every $y\ne z$, some center $c$ would lie in a different component of $G-z$ from $y$, giving $d(c,y)=d(c,z)+d(z,y)\ge 1+d(z,y)$ and hence $d(z,y)\le r-1$; as $d(z,z)=0\le r-1$, this would contradict $\ecc(z)\ge r$.

Let $\mathcal{T}$ be the bipartite block-cut tree of $G$. Map each center to its cut node if it is a cut vertex and to its unique block node otherwise, and let $\mathcal{T}_0$ be the smallest subtree of $\mathcal{T}$ spanning these nodes. Any cut node of degree at least $2$ in $\mathcal{T}_0$ would separate two centers in $G$, impossible. Because $\mathcal{T}$ is bipartite, $\mathcal{T}_0$ contains at most one block node.

Suppose $\mathcal{T}_0$ is a single cut node $z_0$. Then $z_0$ is the unique center of $G$, so by Lemma~\ref{lem:essential}, $G$ has at most one essential vertex. On the other hand, since $z_0$ is a cut vertex, $\mathcal{T}$ has at least two leaves; every leaf of $\mathcal{T}$ is a block node containing only one cut vertex of $G$ (cut nodes have degree at least $2$ in $\mathcal{T}$), so each leaf block contains at most two cut or essential vertices. By Lemma~\ref{lem:block}, each leaf block has order $2$ and its noncut endpoint is a leaf of $G$, hence essential by Lemma~\ref{lem:min}(d). Distinct leaf blocks give at least two essential vertices, a contradiction.

Thus $\mathcal{T}_0$ contains a unique block node $B_0$, and every center of $G$ lies in $B_0$. Root $\mathcal{T}$ at $B_0$, and let $P\subseteq V(B_0)$ be the set of cut vertices of $G$ in $B_0$. For each $p\in P$, let $\mathcal{T}_p$ be the full subtree of $\mathcal{T}$ rooted at $p$ (away from $B_0$), and let $K_p$ be the union of all blocks in $\mathcal{T}_p$. Every path from any center $c\in V(B_0)$ to any $y\in V(K_p)$ passes through $p$, so $d(c,y)=d(c,p)+d(p,y)$. By Lemma~\ref{lem:essential}, any essential vertex in $K_p$ must be the unique vertex of $K_p$ farthest from $p$ (and cannot be the cut vertex $p$). Hence $K_p$ contains at most one essential vertex of $G$.

Since $p$ is a cut vertex, $\mathcal{T}_p$ has at least one child block of $p$. Every leaf of $\mathcal{T}_p$ other than $p$ is a block node (as cut nodes have degree at least $2$ in $\mathcal{T}$) containing only one cut vertex of $G$ and at most one essential vertex; by Lemma~\ref{lem:block} it is a bridge whose noncut endpoint is a leaf of $G$, hence essential. Because $K_p$ contains at most one essential vertex, $\mathcal{T}_p$ has exactly one non-$p$ leaf and is therefore a path from $p$ to that leaf block. Every interior block node on this path contains only two cut vertices of $G$ (its parent and child in $\mathcal{T}_p$) and no essential vertex (the unique essential vertex of $K_p$ is the leaf of the terminal block, which belongs to no other block). By Lemma~\ref{lem:block}, every interior block is also a bridge. Thus $K_p$ is a single pendant path attached at $p$, ending in an essential tip $y_p$.

Distinct roots $p\in P$ yield vertex-disjoint subtrees $\mathcal{T}_p$, so the pendant paths are pairwise disjoint and meet $B_0$ only at $P$. If $B_0$ were a bridge, attaching at most one pendant path to each of its two endpoints would make $G$ a path, contradicting $D\ge3$. Hence $Z:=B_0$ is a two-connected block of order at least $3$. Every nonroot of $Z$ is a noncut vertex of $G$, giving the partition $V(Z)=P\sqcup C\sqcup F$.
\end{proof}

Notice that distances between vertices of $Z$ are the same in $Z$ and in $G$, since the pendant paths are dead ends, and every vertex outside $Z$ has degree $1$ or $2$.

\section{Degree bounds and two budgets}\label{sec:budgets}

For $v\in V(Z)$, let $N_Z(v)=N(v)\cap V(Z)$ and $S_Z(v)=\sum_{u\in N_Z(v)}h_u$.

\begin{lemma}[Core and free degrees]\label{lem:degrees}
Every vertex of $Z$ has degree at least $3$ in $G$, and every vertex of $F$ has degree at least $7$.
\end{lemma}

\begin{proof}
We first note a uniform bound for adjacent vertices $u,w\in V(Z)$. Suppose every vertex of $Z$ has degree at least $d_0\in\{2,3\}$ in $G$, and set $b=d_0^{-1/2}$. Because $u$ has at most one neighbor outside $Z$ (with weight at most $1$) and its other neighbors in $Z$ have weight at most $b$:
\begin{itemize}[leftmargin=2em,itemsep=2pt]
\item if $d_u=2$ (possible only when $d_0=2$), then $u\notin P$ since roots have degree at least $3$, so $S_u-h_w\le b=1/\sqrt{2}$ and $a_u(S_u-h_w)\le (\sqrt{2}-1)/\sqrt{2}=1-1/\sqrt{2}$;
\item if $d_u=3$, then $S_u-h_w\le 1+b$ and $a_u(S_u-h_w)\le (\sqrt{3/2}-1)(1+b)$;
\item if $d_u=s+1\ge4$ ($s\ge3$), then $sa_u=\lambda_u<\frac{1}{2}$, so
\[
 a_u(S_u-h_w)<\frac{1+(s-1)b}{2s}=\frac{b+(1-b)/s}{2}\le \frac{1+2b}{6}.
\]
\end{itemize}

First suppose $w\in V(Z)$ has $d_w=2$, with neighbors $u,v\in V(Z)$. Taking $d_0=2$ and $b=1/\sqrt{2}$, each of the three bounds above is strictly less than $\sqrt{2}-1$:
\begin{itemize}[leftmargin=2em,itemsep=1pt]
\item $1-1/\sqrt{2}<\sqrt{2}-1$ (as $2<3/\sqrt{2}$, i.e.\ $8<9$);
\item $(\sqrt{3/2}-1)(1+1/\sqrt{2})<\frac{9}{40}\cdot\frac{12}{7}=\frac{27}{70}<\frac{41}{100}<\sqrt{2}-1$ (using $\sqrt{3/2}<\frac{49}{40}$, $1/\sqrt{2}<\frac{5}{7}$, and $\sqrt{2}>\frac{141}{100}$);
\item $\frac{1+2/\sqrt{2}}{6}=\frac{1+\sqrt{2}}{6}<\sqrt{2}-1$ (as $7<5\sqrt{2}$, i.e.\ $49<50$).
\end{itemize}
Hence $h_w-a_u(S_u-h_w)>1/\sqrt{2}-(\sqrt{2}-1)=1-1/\sqrt{2}=f_w$. Since $wu\in E(Z)$ is a nonbridge, Lemma~\ref{lem:min}(b) and \eqref{eq:edge} give
\[
 0<A_{wu}=f_wh_v-h_u\bigl(h_w-a_u(S_u-h_w)\bigr)<f_w(h_v-h_u),
\]
so $h_u<h_v$. By symmetry, $A_{wv}>0$ gives $h_v<h_u$, a contradiction. Therefore every vertex of $Z$ has degree at least $3$.

Now let $v\in F$. Then $v$ is a nonroot, so every neighbor $w$ of $v$ lies in $Z$ and has $d_w\ge3$. Applying the bound above with $d_0=3$ and $b=1/\sqrt{3}<\frac{7}{12}<\frac{3}{5}$ (as $144<147$): for $d_w=3$ we get $a_w(S_w-h_v)<\frac{9}{40}\cdot\frac{8}{5}=\frac{9}{25}<\frac{13}{36}$, and for $d_w\ge4$ we get $a_w(S_w-h_v)<\frac{1+14/12}{6}=\frac{13}{36}$. Thus $U_v=\sum_{w\sim v}h_wa_w(S_w-h_v)<\frac{13}{36}S_v$. By Lemma~\ref{lem:calc}(b),(c),
\[
 X_v\ge t_v-\frac{9}{8}U_v>S_v\Bigl(h_v-\frac{13}{32}\Bigr).
\]
If $d_v\le6$, then $h_v\ge 1/\sqrt{6}>13/32$ ($32^2=1024>1014=6\cdot 13^2$), so $X_v>0$, contradicting Lemma~\ref{lem:min}(c). Hence $d_v\ge7$.
\end{proof}

\begin{lemma}[Tip budget]\label{lem:tips}
The root weight $M:=\sum_{p\in P}h_p$ satisfies $M<\frac{3}{2}$.
\end{lemma}

\begin{proof}
If $P=\varnothing$ there is nothing to prove. Otherwise let $Y=\{y_p:p\in P\}$ and $H=G-Y$. Because $Z$ survives intact, $H$ is connected and not a path. Every vertex of $Y$ has a neighbor in $H$ and distances among vertices of $H$ are unchanged, so $\ecc_G(c)\le \ecc_H(c)+1$ for every $c\in V(H)$, giving $\rad(H)\ge r-1$. By minimality of $G$, $R(H)\ge \rad(H)\ge r-1>R(G)-1$, so $R(G)-R(H)<1$.

Let $P_1=\{p\in P:\ell_p=1\}$. The surviving vertices whose degrees decrease in $H$ are the roots in $P_1$ and the penultimate vertices of the paths with $\ell_p\ge2$. Each such penultimate vertex has degree $2$ in $G$, and its only surviving neighbor lies on the same private path and is not a tip-neighbor. Hence every edge between two vertices whose degrees change joins two roots in $P_1$. Comparing $R(G)-R(H)$ with the sum of single-tip drops $\tau_p:=X_{y_p}$, we therefore have
\[
 R(G)-R(H)=\sum_{p\in P}\tau_p-\sum_{pq\in E(G[P_1])}f_pf_q.
\]
For each $p\in P_1$, we have $\tau_p=h_p-f_pS_Z(p)$. By \eqref{eq:quad} and Lemma~\ref{lem:degrees}, summing $f_pf_q\le\frac{1}{8}(f_ph_q+f_qh_p)$ over $E(G[P_1])$ bounds the correction by $\frac{1}{8}\sum_{p\in P_1}f_pS_Z(p)$. Since every core neighbor has degree at least $3$, each $p\in P_1$ satisfies $f_pS_Z(p)\le (d_p-1)f_p/\sqrt{3}<h_p/(2\sqrt{3})$ and therefore
\[
 h_p-\frac{9}{8}f_pS_Z(p)>\left(1-\frac{9}{16\sqrt{3}}\right)h_p>\frac{2}{3}h_p,
\]
using $27^2=729<768=16^2\cdot 3$. Summing over $p\in P_1$ gives $\sum_{p\in P_1}\tau_p-\sum_{pq\in E(G[P_1])}f_pf_q\ge \frac{2}{3}\sum_{p\in P_1}h_p$, with strict inequality whenever $P_1\ne\varnothing$. For $\ell_p=2$, since $h_p\le 1/\sqrt{3}<1/\sqrt{2}$,
\[
 \tau_p=\frac{1}{\sqrt{2}}-\Bigl(1-\frac{1}{\sqrt{2}}\Bigr)h_p
 >\frac{1}{\sqrt{2}}-\Bigl(1-\frac{1}{\sqrt{2}}\Bigr)\frac{1}{\sqrt{2}}=\frac{1}{2},
\]
and for $\ell_p\ge3$ we have $\tau_p=\frac{1}{\sqrt{2}}-(\frac{1}{\sqrt{2}}-\frac{1}{2})=\frac{1}{2}$. In both cases $\tau_p\ge\frac{1}{2}>\frac{2}{3\sqrt{3}}\ge\frac{2}{3}h_p$ ($27>16$). Since $P\ne\varnothing$, summing over all $p\in P$ gives $\frac{2}{3}M<R(G)-R(H)<1$, hence $M<\frac{3}{2}$.
\end{proof}

\begin{lemma}[Core budget]\label{lem:core}
Let $\Sigma=\sum_{e\in E(Z)}A_e$. Then $P\ne\varnothing$ and
\begin{equation}\label{eq:budget}
 0<2\Sigma<\bigl(1-D^{-1/2}\bigr)M.
\end{equation}
\end{lemma}

\begin{proof}
Every edge of $Z$ is a nonbridge and $E(Z)\ne\varnothing$, so $\Sigma>0$ by Lemma~\ref{lem:min}(b). Set $\kappa_v=(\frac{1}{2}-\lambda_v)h_v>0$. Sum \eqref{eq:edge} over $E(Z)$, splitting each $-h_uh_v$ equally between its endpoints. Each $v\in V(Z)$ contributes $f_v\sum_{u\in N_Z(v)}(S_v-h_u)-\frac{1}{2}h_vS_Z(v)$. For a nonroot $v$, $N_Z(v)=N(v)$ and $S_v=S_Z(v)$, giving $((d_v-1)f_v-\frac{1}{2}h_v)S_Z(v)=-\kappa_vS_Z(v)$. For a root $p\in P$, $|N_Z(p)|=d_p-1$ and $S_p=S_Z(p)+h_{x_p}$, giving
\[
 f_p\bigl((d_p-1)(S_Z(p)+h_{x_p})-S_Z(p)\bigr)-\frac{1}{2}h_pS_Z(p)
 =-\kappa_pS_Z(p)+f_p\bigl((d_p-1)h_{x_p}-S_Z(p)\bigr).
\]
Summing over $V(Z)$ yields
\[
 \Sigma=-\sum_{v\in V(Z)}\kappa_vS_Z(v)+\sum_{p\in P}f_p\bigl((d_p-1)h_{x_p}-S_Z(p)\bigr).
\]
Since $\Sigma>0$ and $\kappa_vS_Z(v)>0$, we must have $P\ne\varnothing$. Keeping $-f_pS_Z(p)$ and substituting $S_Z(p)\ge (d_p-1)D^{-1/2}$, $h_{x_p}\le1$, and $(d_p-1)f_p=\lambda_ph_p<\frac{1}{2}h_p$, we obtain $2\Sigma<(1-D^{-1/2})M$.
\end{proof}

\begin{lemma}[Avoidance and bootstrap]\label{lem:boot}
No edge joins $C$ to $P$. Consequently $F\ne\varnothing$, $D\ge7$, and $r\ge4$.
\end{lemma}

\begin{proof}
Let $c\in C$ have witness $w\in V(Z)$, and let $p\in P$. Since $y_p\notin V(Z)$, we have $y_p\ne c$, so $d(w,p)+\ell_p=d(w,y_p)\le r-1$ while $d(w,c)=r$. By the triangle inequality, $d(c,p)\ge d(w,c)-d(w,p)\ge\ell_p+1\ge2$.

If $F=\varnothing$, then $V(Z)=P\sqcup C$; since $Z$ is connected, $P\ne\varnothing$ (Lemma~\ref{lem:core}), and no edge joins $C$ to $P$, we get $V(Z)=P$. Every root $p\in P$ has $d_p\le |V(Z)|$ (at most $|V(Z)|-1$ core neighbors plus $x_p$), so $M\ge \sqrt{|V(Z)|}\ge\sqrt{3}>\frac{3}{2}$, contradicting Lemma~\ref{lem:tips}. Hence $F\ne\varnothing$, and Lemma~\ref{lem:degrees} gives $D\ge7$. Then $n\ge D+1\ge8$, so Lemma~\ref{lem:order}(a) gives $r>R(G)\ge\sqrt{7}>2$, whence $r\ge3$. If $r=3$, then $\sqrt{n-1}\le R(G)<3$ forces $n\le9$, while Lemma~\ref{lem:order}(b) gives $n\ge 2r+D-2\ge11$, a contradiction. Therefore $r\ge4$.
\end{proof}

\section{Mutual witness pairs and the contradiction}\label{sec:counting}

Call a pair $\{u,v\}$ of centers of $G$ a \emph{mutual pair} if each is the unique farthest vertex of the other. Distinct mutual pairs are disjoint, since a vertex has at most one unique farthest vertex. Let $C_0$ be the union of all mutual pairs.

\begin{lemma}[Witness injection]\label{lem:witness}
We have $C_0\subseteq C$ and $|C\setminus C_0|\le |F|$.
\end{lemma}

\begin{proof}
Each member of a mutual pair is a center (hence in $V(Z)$) and is witnessed by its partner, so by Lemma~\ref{lem:essential} it is essential, hence noncut and not in $P$; thus $C_0\subseteq C$.

Let $Y=\{y_p:p\in P\}$. For each target $t\in C\cup Y$, choose one witness $\omega(t)\in V(Z)$. A center has at most one unique farthest vertex, so $\omega$ is injective, and its image $W=\omega(C\cup Y)\subseteq V(Z)$ has size $|C|+|Y|=|C|+|P|=|V(Z)|-|F|$. If $c\in C\cap W$, say $c=\omega(t)$, then $c$ is a center whose unique farthest vertex is $t$ (at distance $r$). Since $\omega(c)$ is also at distance $r$ from $c$, uniqueness gives $\omega(c)=t$. Thus $t$ is a center, hence $t\in V(Z)$ and $t\notin Y$, so $t\in C$ and $\{c,t\}$ is a mutual pair. Therefore $C\cap W\subseteq C_0$, whence $C\setminus C_0\subseteq V(Z)\setminus W$ and $|C\setminus C_0|\le |V(Z)|-|W|=|F|$.
\end{proof}

\begin{lemma}[Deleting a mutual pair]\label{lem:pairs}
For every mutual pair $\{u,v\}\subseteq C_0$, the graph $G-\{u,v\}$ is connected with $\rad(G-\{u,v\})\ge r$, and $X_u+X_v=R(G)-R(G-\{u,v\})<0$.
\end{lemma}

\begin{proof}
By Lemma~\ref{lem:boot}, $d(u,v)=r\ge4$. Every $y\notin\{u,v\}$ satisfies $d(y,u)\le r-1$ and $d(y,v)\le r-1$, and therefore retains a vertex outside $\{u,v\}$ at distance at least $r$ in $G$. Because vertex deletion does not decrease distances, if $G-\{u,v\}$ is connected then $\rad(G-\{u,v\})\ge r$. Its order is $n-2\ge 2r+D-4\ge 2r+3$ by Lemma~\ref{lem:order}(b) and $D\ge7$. If $G-\{u,v\}$ is an even path $P_{2s}$, then $2s\ge 2r+4$ and $R(P_{2s})>r>R(G)$; otherwise minimality gives $R(G-\{u,v\})\ge r>R(G)$. Since $d(u,v)\ge4$, their closed neighborhoods are disjoint and no edge joins them. The two deletions therefore remove disjoint sets of edges, and each surviving edge has its weight changed by at most one of the deletions. Hence $R(G)-R(G-\{u,v\})=X_u+X_v<0$.

It remains to show that $G-\{u,v\}$ is connected. Suppose instead that it has components $G_1,\dots,G_k$ with $k\ge2$. Because $u,v\in C$ are nonroots in $Z$, every pendant path remains attached to its root in $Z-\{u,v\}$, so each $G_i$ consists of a component $Z_i$ of $Z-\{u,v\}$ together with its attached pendant paths. If $Z_i$ contained no neighbor of $u$, then $Z_i$ would already be disconnected from $u$ in $Z-v$, contradicting the two-connectivity of $Z$. Thus every $G_i$ contains a neighbor of $u$, and symmetrically a neighbor of $v$.

For each $i\in\{1,\dots,k\}$, form a connected graph $H_i$ from $G[V(G_i)\cup\{u,v\}]$ by attaching $d_u-|N(u)\cap V(G_i)|$ new leaves at $u$ and $d_v-|N(v)\cap V(G_i)|$ new leaves at $v$. Since $k\ge2$ and every component meets both $N(u)$ and $N(v)$, each $H_i$ receives at least one new leaf at $u$ and at least one at $v$. Every original vertex in $H_i$ retains its degree in $G$, and $uv\notin E(G)$ (as $d(u,v)\ge4$), so the original edges of $G$ are partitioned among $H_1,\dots,H_k$ with unchanged $Q$-weights. The new leaves at $u$ contribute $\sum_{i=1}^k(d_u-|N(u)\cap V(G_i)|)/d_u=k-1$ to $\sum_{i=1}^k Q(H_i)$, and likewise those at $v$ contribute $k-1$. Hence
\[
 \sum_{i=1}^k Q(H_i)=Q(G)+2(k-1).
\]
In each $H_i$, any path between a new leaf at $u$ and a new leaf at $v$ uses only original edges between $u$ and $v$, so its length is at least $d(u,v)+2=r+2$. Theorem~\ref{thm:dls} therefore gives $Q(H_i)\ge r/2+1$, and summing yields
\[
 Q(G)\ge k\Bigl(\frac{r}{2}+1\Bigr)-2(k-1)=r+(k-2)\Bigl(\frac{r}{2}-1\Bigr)\ge r,
\]
contradicting $R(G)\ge Q(G)$ and $R(G)<r$.
\end{proof}

\begin{proof}[Proof of Theorem~\ref{thm:main}]
Every $v\in F\cup C_0$ is a nonroot of $Z$, so all edges incident to $v$ lie in $E(Z)$ and all neighbors of $v$ have degree at least $3$ (Lemma~\ref{lem:degrees}). By \eqref{eq:star},
\[
 X_v\ge \frac{9}{8}\Bigl(\bigl(\lambda_v-\tfrac{1}{9}\bigr)t_v-\sigma_v\Bigr).
\]
Sum this inequality over $F\cup C_0$. Because $F\ne\varnothing$ (Lemma~\ref{lem:boot}), $X_v<0$ for every $v\in F$ (Lemma~\ref{lem:min}(c)), and $X_u+X_v<0$ for every mutual pair $\{u,v\}\subseteq C_0$ (Lemma~\ref{lem:pairs}), the sum of $X_v$ over $F\cup C_0$ is strictly negative. Each positive core-edge change $A_e$ is counted at most twice in $\sum_{v\in F\cup C_0}\sigma_v$, so by \eqref{eq:budget},
\begin{equation}\label{eq:sumstar}
 \sum_{v\in F\cup C_0}\bigl(\lambda_v-\tfrac{1}{9}\bigr)t_v<2\Sigma<\bigl(1-D^{-1/2}\bigr)M.
\end{equation}

For $d\ge3$, the function $d\mapsto(\lambda(d)-\frac{1}{9})\sqrt{d}$ is positive and increasing, with
\begin{align*}
 \bigl(\lambda(7)-\tfrac{1}{9}\bigr)\sqrt{7}&>\Bigl(\frac{12}{25}-\frac{1}{9}\Bigr)\frac{5}{2}=\frac{83}{90}>\frac{9}{10},\\
 \bigl(\lambda(3)-\tfrac{1}{9}\bigr)\sqrt{3}&>\Bigl(\frac{2}{5}-\frac{1}{9}\Bigr)\frac{5}{3}=\frac{13}{27}>\frac{9}{20},
\end{align*}
using $\sqrt{7/6}<13/12$ ($1008<1014$), $\sqrt{7}>5/2$, $\sqrt{3/2}<3/2$, and $\sqrt{3}>5/3$. Every $v\in V(Z)$ satisfies $t_v=h_vS_v\ge d_v(d_vD)^{-1/2}=\sqrt{d_v/D}$, with $d_v\ge7$ on $F$ and $d_v\ge3$ on $C_0$. Setting $x=\sqrt{D}$, inequality \eqref{eq:sumstar} therefore gives
\[
 |F|+\frac{1}{2}|C_0|<\frac{10}{9}M(x-1).
\]
Combining this with $|P|\le Mx$, $M<\frac{3}{2}$ (Lemma~\ref{lem:tips}), and $|V(Z)|=|P|+|F|+|C_0|+|C\setminus C_0|\le |P|+2(|F|+\frac{1}{2}|C_0|)$ (Lemma~\ref{lem:witness}), we obtain
\begin{align}
 |F|+|P|&<\frac{19}{6}x-\frac{5}{3}<D,\label{eq:fp}\\
 |V(Z)|&<\frac{29}{6}x-\frac{10}{3}<5x-3<D+4.\label{eq:z}
\end{align}
The final inequalities hold because $x^2-(\frac{19}{6}x-\frac{5}{3})=(x-\frac{5}{2})(x-\frac{2}{3})>0$ for $x\ge\sqrt{7}>\frac{5}{2}$, and $x^2+4-(5x-3)=(x-\frac{5}{2})^2+\frac{3}{4}>0$.

Now let $v$ be a vertex of maximum degree $D$; since vertices outside $Z$ have degree at most $2$, we have $v\in V(Z)$. If $v\in P$, or if $v\in F$ has no neighbor in $C$, then Lemma~\ref{lem:boot} (no $C$--$P$ edges) gives $D\le |F|+|P|$ (counting the one external neighbor when $v\in P$), contradicting \eqref{eq:fp}. Otherwise $v$ is a nonroot of $Z$ and either $v\in C$ or $v$ has a neighbor $c\in C$. In the first case $v$ has a witness $w\in V(Z)$ at distance $r\ge4$; in the second, $c$ has a witness $w\in V(Z)$ at distance at least $r-1\ge3$ from $v$. In either case, because core distances equal distances in $G$, the closed neighborhoods of $v$ and $w$ in $Z$ are disjoint. The first has $D+1$ vertices (since $v\notin P$) and the second has at least $3$ (since $Z$ is two-connected), so $|V(Z)|\ge D+4$, contradicting \eqref{eq:z}.

This contradiction proves $R(G)\ge\rad(G)$ for every connected $G\ne P_{2s}$ ($s\ge2$). Equality for $K_1$, $P_2$, and $C_{2k}$ ($k\ge2$) follows from the formulas above, as does $R(P_{2s})=s-\frac{3}{2}+\sqrt{2}>s-1$.
\end{proof}

\section{Concluding remarks}\label{sec:remarks}

The proof does not classify the equality cases in Theorem~\ref{thm:main}. Exact enumeration through order eight finds only $K_1$, $P_2$, and the even cycles, but a general classification remains open. A second question concerns the harmonic index $H(G)=\sum_{uv\in E(G)}2/(d_u+d_v)$. Since $H(G)\le R(G)$, the corresponding inequality $H(G)\ge\rad(G)$, with the same even-path exceptions, is stronger and remains open in general.

\section*{Declaration of AI usage}

Large language models were used to explore proof strategies, assist with drafting and checking the arguments, and help develop the Lean~4 formalization and supplementary computational checks. The proofs in this manuscript are analytical and do not rely on numerical experiments or formal verification. Separately, the accompanying Lean~4 development verifies the main theorem end to end and also proves the cited diameter bound of Dvo\v r\'ak, Lidick\'y, and \v Skrekovski. The author takes full responsibility for the content of this manuscript.

\end{document}